\documentclass[11pt,reqno]{amsart}
\usepackage[T1]{fontenc}
\usepackage[utf8]{inputenc}
\usepackage[a4paper,textwidth=155mm,textheight=235mm,centering]{geometry}
\usepackage{lmodern,amsmath,amssymb,amsthm,mathtools,microtype}
\usepackage{microtype,booktabs}
\usepackage[hidelinks]{hyperref}
\usepackage[nameinlink,noabbrev]{cleveref}
\allowdisplaybreaks

\usepackage{fancyhdr}
\usepackage{enumitem,needspace}
\usepackage[hidelinks]{hyperref}
\usepackage{etoolbox}
\makeatletter
\patchcmd{\@setauthors}{\MakeUppercase}{}{}{}
\patchcmd{\@settitle}{\uppercasenonmath\@title}{}{}{}
\patchcmd{\section}{\scshape}{}{}{}  % 移除 section 的小型大写
\patchcmd{\subsection}{\scshape}{}{}{}
\patchcmd{\subsubsection}{\scshape}{}{}{}
\patchcmd{\abstract}{\scshape}{}{}{}  % 移除 abstract 的小型大写
\makeatother

\hypersetup{pdftitle={Countable mixtures in long-range percolation and dimension formulas for groups},pdfauthor={},pdfsubject={Long-range percolation, weighted self-avoiding walks, and group growth}}
\numberwithin{equation}{section}
\newtheorem{theorem}{Theorem}[section]

\newtheorem{lemma}[theorem]{Lemma}

\newtheorem{problem}[theorem]{Problem}
\theoremstyle{definition}
\newtheorem{definition}[theorem]{Definition}

\theoremstyle{remark}
\newtheorem{remark}[theorem]{Remark}

\newcommand{\Prob}{\mathbb P}
\newcommand{\E}{\mathbb E}
\newcommand{\N}{\mathbb N}
\newcommand{\Z}{\mathbb Z}
\newcommand{\R}{\mathbb R}
\newcommand{\one}{\mathbf 1}
\newcommand{\M}{\mathcal M}
\newcommand{\Mzero}{\mathcal M_0}
\DeclareMathOperator{\supp}{supp}
\DeclareMathOperator{\Var}{Var}
\DeclareMathOperator{\Cov}{Cov}
\DeclareMathOperator{\Pois}{Poisson}
\DeclareMathOperator{\pdim}{pdim}
\DeclareMathOperator{\epdim}{epdim}
\newcommand{\nudim}{\nu\!\operatorname{dim}}
\newcommand{\lc}{\lambda_c}
\newcommand{\polyW}{\mathsf W}
\newcommand{\expW}{\mathsf E}
\newcommand{\doi}[1]{\href{https://doi.org/#1}{\nolinkurl{#1}}}
\setlist[enumerate]{label=\textup{(\roman*)},leftmargin=2.1em,itemsep=3pt,topsep=5pt}
\allowdisplaybreaks[1]

\title[Countable mixtures and percolation dimensions]{\large \bf Countable mixtures in long-range percolation\texorpdfstring{\\}{} and dimension formulas for groups\footnote{The project is supported partially by CNNSF (No.\,12671180), and by
the 111 Project (No.\,D23017) and Program for Science and Technology Innovative Research Team in Higher Educational Institutions of Hunan Province of China.}}

\author[]{Jing Liu, Kainan Xiang\\
\footnotesize{Hunan Key Laboratory for Computation and Simulation in Science and Engineering \&\\
   Key Laboratory of Intelligent Computing and Information Processing of Ministry of Education \&\\
   National Center for Applied Mathematics in Hunan \& \\
   School of Mathematics and Computational Science, Xiangtan University\\
   Xiangtan City 411105, Hunan Province, P. R. China}\\
\footnotesize{Emails: \  jingliu0813@126.com (Liu)\ \ \ \  kainan.xiang@xtu.edu.cn (Xiang)}}

\date{}

\begin{document}
\begin{abstract}
Let $G$ be a countably infinite group with identity $e$ and $(q_n)_n$ symmetric, finitely supported probability measures with $ q_n(e)=0$ and $\|q_n\|_\infty\to 0\ (n\rightarrow\infty)$. We prove that for any $t\in (1,\infty)$,
long-range percolation associated to a deterministic countable convex combination $\mu_t$ of a subsequence of $(q_n)_n$ percolates at intensity $t$; and thus a finite-valued symmetric nonnegative function $w$ dominates a sequence of probability measures with percolation thresholds (resp.\,\,weighted connective constants) tending to $1$ iff $\Vert w\Vert_1=\infty.$ These give a negative answer to Problem 8.5 in Georgakopoulos and Haslegrave [(2020). Percolation on an infinitely generated group. {\it Comb. Probab. Comput.} {\bf 29(4)}, 587-615.]. Then we verify that when $G$ is finitely generated, its percolation and connective dimensions equal the polynomial growth exponent, while its exponential percolation dimension equals the stretched-exponential growth exponent; which answer positively Problems 5.1, 8.1 and Conjecture 8.3 in Georgakopoulos (2024, arXiv:2404.17278 [math.PR]). Finally, we modify percolation dimension to infinite connected graphs by introducing kernel dimension and escape percolation dimension, and show that the canopy tree has an infinite kernel dimension and an escape percolation dimension of $1.$\\

\vskip 1mm

\end{abstract}

\maketitle

\section{\bf Introduction and main results}\label{sec:intro}
Long-range percolation associates a translation-invariant random graph with a symmetric probability measure on a group. The normalization by total mass makes it possible to compare critical parameters for measures with different supports. Georgakopoulos~\cite{Ge2024} introduced percolation (resp.\,\,connective) dimensions by combining decay bounds on these measures with critical parameters approaching the branching-process lower bound (resp.\,\,the connective constant upper bound),
to capture the dead-end phenomena and the large scale geometry of groups. We determine explicit formulas of these dimensions by proving a countable-mixture theorem and a criterion for general pointwise envelopes; and modify percolation dimension to infinite connected graphs by introducing kernel dimension and escape percolation dimension, and study these two dimensions for the canopy tree.

\subsection{Countable mixtures and dimension formulas for groups}

Let $G$ be a countably infinite group with identity $e$. Write $\M(G)$ for the functions (probabilities) $\mu:\ G\to[0,1]$ with $\sum_g\mu(g)=1$ and $\mu(g)=\mu(g^{-1})$, and set
$$\Mzero(G)=\{\mu\in\M(G):\ \mu(e)=0\}.$$
More generally, for a symmetric nonnegative summable function $J$ on $G$, assign to each \emph{unordered} pair $\{x,y\}$ of distinct vertices an independent Poisson random variable $N_{\{x,y\}}$ of mean $J\left(x^{-1}y\right)$. The pair is open when this variable is positive. Its law is denoted by $\Prob_J$, and
$$C(x)=C_J(x)$$
denotes the open cluster of $x$. The value $J(e)$ is ignored for connectivity. For $\mu\in\M(G)$, put
\begin{equation}\label{eq:criticaldef}
 \theta_\mu(\lambda)=\Prob_{\lambda\mu}(|C(e)|=\infty),\ \lc(\mu)=\sup\{\lambda\ge 0:\ \theta_\mu(\lambda)=0\}.
\end{equation}
By comparing with the Poisson branching process, it is easy to see $\lc(\mu)\ge 1.$

\begin{theorem}[Countable mixtures]\label{thm:mixture}
Let $(q_n)_{n\ge1}\subset\Mzero(G)$ be finitely supported and satisfy $\|q_n\|_\infty\to0$. For any $t\in (1,\infty)$, there are deterministic indices $n_0<n_1<\cdots$ and strictly positive weights $(a_i)_{i\ge 0}$ with $\sum_i a_i=1$ such that
\[
 \mu_t=\sum_{i\ge0}a_iq_{n_i}\ \text{satisfies} \ \theta_{\mu_t}(t)>0,\ \mbox{and}\ \mu_t(g)\le W(g)\ \mbox{if each}\ q_n(g)\leq W(g)\ (g\in G).
\]
\end{theorem}

Note that in Theorem \ref{thm:mixture},  $G$ is not necessarily finitely generated, $1\le\lc(\mu_t)\le t$; and the conclusion concerns a countable mixture, not one of the measures $q_n$, which is essential. Refer to the following

\begin{remark}[Countable mixtures are necessary]
(i) Any finitely supported $\mu\in\M(\Z)$ has
$\lc(\mu)=\infty.$
{\it Indeed}, choose $R\ge 1$ with $[-R,R]$ containing the support, fix any $\lambda\in [0,\infty),$ and the probability that no open edge crosses the cut between $k$ and $k+1$ is
\[
 p_{\mathrm{cut}}
 =\exp\left(-\lambda\sum_{x\le k<y}\mu(y-x)\right)
 =\exp\left(-\lambda\sum_{r=1}^R r\mu(r)\right)>0.
\]
Cuts spaced by more than $R$ use disjoint edge families and hence are independent. On the right side of the origin there is almost surely a closed cut between some $rR$ and $rR+1$ with $r\in\mathbb{Z}_{+}=\{0,1,\cdots\}$: Given any $m\in\mathbb{Z}_{+},$ the probability of no closed cut in $m$ successive trials
between $jR$ and $jR+1$ for all $0\le j\leq m-1$ and immediately occurring a closed cut between $mR$ and $mR+1$ in the $m+1$-th trial is $(1-p_{\mathrm{cut}})^m p_{\mathrm{cut}}$; which is a geometric distribution with parameter
$p_{\mathrm{cut}}.$ Similarly, on the left side of the origin there is almost surely a closed cut between some $-rR$ and $-rR-1$ with $r\in\mathbb{Z}_{+}$. Thus
$$\text{$|C(0)|<\infty$ almost surely; and further $\lc(\mu)=\infty.$}$$

(ii) Let $C_2=\Z/2\Z$, $G=\bigoplus_{k\ge1}C_2$, and $H_n=\bigoplus_{k=1}^n C_2$, and let $q_n$ be uniform on $H_n\setminus\{e\}$.
Then every finite convex combination of the $q_n$ has infinite percolation threshold, since a finite convex combination is supported in some finite subgroup $H_N$, and all of its clusters are confined to finite left cosets of $H_N$.
%These examples also show why the superposition argument does not imply percolation in a finite truncation. Each vertex in a summable-intensity model has finite open degree almost surely, but an infinite cluster may use colors with unbounded indices.
\end{remark}
\vskip 2mm
A {\it self-avoiding walk} (SAW) of length $n\in\mathbb{N}=\{1,2,\cdots\}$ in $G$ is
$$\text{a sequence $S=g_0,g_1,\cdots,g_n$ of distinct elements of $G.$}$$
Write $\Gamma_n(g)$ for the set of all SAWs of length $n$ starting from $g\in G.$
Given any $\mu\in\M(G)$, and any SAW $S=g_0,g_1,\cdots,g_n$,
define the weight
$$w_\mu(S)=\prod_{i=0}^{n-1}\mu\left(g_i^{-1}g_{i+1}\right),$$
and the weighted SAW partition function
\begin{equation}\label{eq:Zm}
 Z_n(\mu)=\sum_{\gamma\in\Gamma_n(e)} w_\mu(\gamma),\ Z_0(\mu)=1,
\end{equation}
and the connective constant $\nu(\mu)=\lim\limits_{m\to\infty}Z_m(\mu)^{1/m}$.

\begin{remark} Given any $\mu\in\M(G).$
To see the existence of the limit $\lim\limits_{m\to\infty}Z_m(\mu)^{1/m}$, note
\begin{eqnarray*}
&&Z_n(\mu)=\sum_{\gamma\in\Gamma_n(e)} w_\mu(\gamma)=\sum_{\gamma\in\Gamma_n(g)} w_\mu(\gamma), \ g\in G,\\
&&Z_{n+m}(\mu)\leq Z_n(\mu)Z_m(\mu),\ n,m\in\mathbb{N}.
\end{eqnarray*}
For any fixed $k$, write $m=qk+r$ with $0\le r<k$. Then $Z_m(\mu)\le Z_k(\mu)^qZ_r(\mu)\le Z_k(\mu)^q$, and
\[
 \limsup_{m\to\infty}Z_m(\mu)^{1/m}\le Z_k(\mu)^{1/k}.
\]
Taking the infimum over $k$ proves convergence to $\inf_k Z_k(\mu)^{1/k}\in [0,1]$. Similarly to \cite[Proposition 7.12]{Ly-Pe2016}, by the usual first-moment argument for SAWs, one can prove
\begin{eqnarray}\label{eq:comparison}
\lc(\mu)\ge 1/\nu(\mu)\ \left(1/0=\infty\right).
\end{eqnarray}

Furthermore,
\begin{eqnarray}\label{eq:SAWbounds}
&& 0\le\nu(\mu)\le
 \left(1-\sum_g\mu(g)^2\right)^{1/2}\le 1;\\
&&\label{eq:atom}
 \mbox{when some $\mu(g)\ge \delta>0$},\
 \lc(\mu)\ge(1-\delta^2)^{-1/2}>1, \  \nu(\mu)\le(1-\delta^2)^{1/2}<1.
\end{eqnarray}
{\it Indeed}, let $Y_1,\cdots,Y_{2m}$ be independent with law $\mu$. Their right-product path is self-avoiding with probability $Z_{2m}(\mu)$. Self-avoidance requires $Y_{2k}\ne Y_{2k-1}^{-1}$ for any $1\le k\le m$.
These disjoint increment-pair events are independent, and symmetry gives
\[
 Z_{2m}(\mu)\le
 \left(1-\sum_g\mu(g)\mu(g^{-1})\right)^m
 =\left(1-\sum_g\mu(g)^2\right)^m.
\]
Taking $2m$-th roots proves~\eqref{eq:SAWbounds} and further \eqref{eq:atom} (noting \eqref{eq:comparison}).
\end{remark}

\begin{theorem}[Envelope criterion]\label{thm:envelope}
Let $w:\ G\to[0,\infty)$ be symmetric. Then the following are equivalent:
\begin{enumerate}
\item $\sum_{g\in G}w(g)=\infty$;
\item there are $\mu_j\in\Mzero(G)$ with $\mu_j\le w$ and $\lc(\mu_j)\to 1$ ($j\rightarrow\infty$);
\item there are $\mu_j\in\Mzero(G)$ with $\mu_j\le w$ and $\nu(\mu_j)\to 1$ ($j\rightarrow\infty$).
\end{enumerate}
\end{theorem}

\begin{remark}\label{re:threshhold-1}
The equivalences in Theorem \ref{thm:envelope} remain valid if, in either sequence condition, $\Mzero(G)$ is replaced by $\M(G)$ and the bound is replaced by $\mu_j\le B w$ for some fixed $B\in(0,\infty)$. In particular, whenever $w$ is nonsummable,
\[
 \inf\left\{\lc(\mu):\ \mu\in\Mzero(G),\ \mu\le w\right\}=1.
\]
The infimum is not attained: By \eqref{eq:atom}, $\lc(\mu)>1$ for any $\mu\in\M(G).$

When $\supp w=\{g\in G:\ w(g)\not=0\}$ generates $G$, the witnessing measures can also be chosen to generate $G$.
{\it Actually}, enumerate $\supp w\setminus\{e\}$ and require $F_n$ in \eqref{eq:def-q_n} to contain its first $n$ elements and their inverses. Enlarging $F_n$ preserves $A_n\ge1$ and both bounds on $q_n$
in \eqref{eq:q_n-norm}. Each such listed point has positive $q_n$-mass for all sufficiently large $n$. Every infinite subsequence used in Theorem~\ref{thm:mixture}, with strictly positive weights, therefore has a mixture whose support is exactly $\supp w\setminus\{e\}$.

Therefore, by either of Theorems~\ref{thm:mixture} and \ref{thm:envelope}, for every countably infinite group $G$,
\[
\inf\left\{\lambda_c(\mu):\ \mu\in\M_0(G),\ \supp\mu\ \mbox{generates}\ G\right\}=1;
\]
which answers negatively Georgakopoulos and Haslegrave \cite[Problem 8.5]{Ge-Ha2020}.
\end{remark}

Now assume $G$ is infinite and finitely generated. Fix a finite symmetric generating set, write $d_G(\cdot,\cdot)$ for its word metric and $|g|=d_G(e,g)$ for word length of $g\in G.$ Let
\[
 B_G(R)=\left\{g\in G:\ |g|\le R\right\},\ V_G(R)=|B_G(R)|.
\]

\begin{definition} [Uniform-envelope dimensions]\label{def:dimensions}
For $s>0$, let $\polyW_s(G)$ be the assertion that there are $B>0$ and measures $\mu_j\in\M(G)$ such that
\[
 \mu_j(g)\le B(1+|g|)^{-s}\ (j\ge1,\ g\in G),\ \lc(\mu_j)\rightarrow 1\ (j\rightarrow \infty).
\]
Define $\polyW_s^\nu(G)$ by replacing the last condition with $\nu(\mu_j)\to 1\ (j\rightarrow \infty)$. Set
\[
 \pdim(G)=\sup\left\{s>0:\ \polyW_s(G)\right\},\ \nudim(G)=\sup\left\{s>0:\ \polyW_s^\nu(G)\right\}.
\]
For $0<s\le1$, let $\expW_s(G)$ assert that there are constants $B,c>0$ and $\mu_j\in\M(G)$ with
\[
 \mu_j(g)\le B\exp\left\{-c|g|^s\right\}\ (j\ge1,\ g\in G),\ \lc(\mu_j)\rightarrow 1\ (j\rightarrow \infty).
\]
Put
\[
 \epdim(G)=\sup\left\{s\in(0,1]:\expW_s(G)\right\}.
\]
The supremum of an empty set of admissible positive exponents is defined to be zero.
\end{definition}

\begin{remark} Recall that $\pdim(G)$, $\nudim(G)$ and $\epdim(G)$ are the uniform-envelope sequence formulations of the dimensions in Georgakopoulos~\cite{Ge2024}, and are called respectively
percolation dimension, connective dimension and exponential percolation dimension of group $G.$
%No finite-support condition is imposed on the witnessing measures in Definition \ref{def:dimensions}.
%The constants are chosen before the entire witnessing sequence. Proposition~\ref{prop:normalization} proves that the use of $1+|g|$, non-strict inequalities, and a stretched-exponential prefactor does not change the admissible exponents relative to the corresponding strict decay conditions.
\end{remark}

Define the upper growth exponents
\begin{equation}\label{eq:growthexponents}
 d_+(G)=\limsup_{R\to\infty}\frac{\log V_G(R)}{\log R},
 \  \alpha_+(G)=\limsup_{R\to\infty}\frac{\log\log V_G(R)}{\log R}.
\end{equation}
It is well-known that $d_+(G)=\lim\limits_{R\to\infty}\frac{\log V_G(R)}{\log R}\in[1,\infty].$ Clearly $\alpha_+(G)\in [0,1].$

\begin{theorem}[Dimension formulas]\label{thm:dimensions}
For any infinite finitely generated group $G$,
\begin{equation}\label{eq:dimensionformulas}
 \pdim(G)=\nudim(G)=d_+(G),\ \epdim(G)=\alpha_+(G).
\end{equation}
More precisely, for any $s>0$,
\begin{equation}\label{eq:polycriterion}
 \polyW_s(G)\ \Longleftrightarrow\ \polyW_s^\nu(G)
 \ \Longleftrightarrow\ \sum_{g\in G}(1+|g|)^{-s}=\infty;
\end{equation}
and for any $0<s\le1$,
\begin{equation}\label{eq:expcriterion}
 \expW_s(G)
 \ \Longleftrightarrow\ \exists\, c>0:\ \sum_{g\in G}\exp\left\{-c|g|^s\right\}=\infty
 \ \Longleftrightarrow\
 \limsup_{R\to\infty}\frac{\log V_G(R)}{R^s}>0.
\end{equation}
\end{theorem}

\begin{remark} The following equivalent upper-bound description holds:
\begin{equation}\label{eq:alphainf}
 \alpha_+(G)=\inf\left\{a>0:\ \exists\, C<\infty,\ V_G(R)\le \exp\left\{CR^a\right\}
                 \   \text{for any}\ R\ge 1\right\}.
\end{equation}
{\it Actually}, any bound in the displayed set gives $\alpha_+(G)\le a$ by taking logarithms twice. Conversely, if $a>\alpha_+(G)$, choose $\alpha_+(G)<u<a$; the limsup definition supplies
$$V_G(R)\le \exp\left\{C R^u\right\}\ (R\ge 1)\ \mbox{for a constant}\ C>0.$$

Recall for groups $G$ and $H$, a map $f:G\to H$ is an $(L,A)$-quasi-isometry if $L\ge 1$, $A\ge 0$,
$$L^{-1}d_G(x,y)-A\le d_H(f(x),f(y))\le Ld_G(x,y)+A\ \mbox{for all}\ x,y,$$
and every point of $H$ has distance at most $A$ from $f(G)$. Then since $d_+(G)$ is invariant under quasi-isometries between infinite finitely generated groups, by Theorem \ref{thm:dimensions}, both percolation dimension $\pdim(G)$ and connective dimension $\nudim(G)$
possess quasi-isometric invariance, and thus \cite[Conjecture 8.3]{Ge2024} is true. Again by Theorem \ref{thm:dimensions}, $\pdim(G)\geq 1$, which answers affirmatively \cite[Problem 8.1]{Ge2024}; and $\pdim(G)=\infty$ holds for any group of
super-polynomial growth, namely \cite[Problem 5.1]{Ge2024} has a positive answer. Finally, $\alpha_+(G)$ is of quasi-isometric invariance, and so is $\epdim(G):$ {\it Indeed}, it is easy to obtain that
\begin{enumerate}
\item[] for groups $G$ and $H$ are quasi-isometric with an $(L,A)$-quasi-isometry $f$, there exist constants $C_1,C_2,C_3>0$ such that
\begin{equation}\label{eq:volumeQI}
 V_G(R)\le C_1V_H(C_2R+C_3),\ V_H(R)\le C_1V_G(C_2R+C_3),\ R\ge 1.
\end{equation}
Hence, as $R\to\infty$,
\[
 \log\log\bigl(C_1V_H(R)\bigr)
 =\log\log V_H(R)+o(1),\ \mbox{and}\ \log(C_2R+C_3)/\log R\to 1;
\]
and further by \eqref{eq:volumeQI}, $\alpha_+(G)=\alpha_+(H)$.
\end{enumerate}
\end{remark}

\subsection{Kernel dimension, escape percolation dimension, and the canopy tree}
 For a locally finite connected infinite graph $X=(V(X),E(X))$ with vertex set $V(X)$ and edge set $E(X),$ let $d_X(\cdot,\cdot)$ be its graph distance and
\[
 B_X(x,r)=\{y\in V(X):\ d_X(x,y)\le r\},\ r\in\mathbb{Z}_+,\ x\in V(X).
\]

Recall the binary canopy tree:  Begin with a ray $\Gamma=x_0x_1\cdots$. For each $h\ge1$, join $x_h$ by one edge to the root of a disjoint complete binary tree of depth $h-1$. Call the resulting tree $\mathcal{T}$ the binary canopy tree.
Let $F_h$ be the leaves in the branch attached at $x_h$. Then
\begin{equation}\label{eq:canopyleaves}
 |F_h|=2^{h-1},\ d_{\mathcal T}(u,v)=2k \ (u\in F_h,\ v\in F_k,\ h<k).
\end{equation}
Note $\mathcal{T}$ with the following random root $o$ is the Benjamini-Schramm limit of the ball sequence of $3$-regular tree:
$$\mathbb{P}[o=x_k]=\frac{1}{2^{k+1}},\ k\in\mathbb{Z}_+.$$
For more information and other canopy trees, see Pete \cite[Section 14.1]{Pet2024}.
Clearly $\mathcal{T}$ has exponential volume growth and a plenty of dead ends. However it behaves like an `1-dimensional' graph in certain respects: it has a trivial phase transition for Bernoulli bond percolation.

Therefore, one perhaps expects that
\begin{enumerate}
\item[] there is a natural extension or variant of percolation dimension $\pdim$ for arbitrary graphs such that it can capture the dead-end phenomena and the large scale geometry of graphs, and is finite for a certain class of groups/graphs with super-polynomial volume growth; and the dimension for the canopy tree $\mathcal{T}$ is one.
\end{enumerate}
We now explore such a possibility.
\smallskip

A symmetric stochastic kernel on $X$ is a function $K:\ V(X)^2\to [0,1]$ such that
\begin{equation}\label{eq:stochastic}
 K(x,y)=K(y,x),\ \sum_{z\in V(X)}K(x,z)=1,\ x,y\in V(X).
\end{equation}
For $\lambda\ge0$, distinct unordered pairs are independently open, with probability
\begin{equation*}
 p_\lambda(\{x,y\})=1-\exp\{-\lambda K(x,y)\},\ x\ne y;
\end{equation*}
and denote by $\mathbb{P}_{\lambda K}$ the corresponding product probability measure. Diagonal mass creates no connection. Define
\begin{equation*}
 \lambda_c(K)=\inf\{\lambda\ge 0:\ \mathbb{P}_{\lambda K}(\text{There is an infinite component})>0\}\ (\inf\varnothing=\infty).
\end{equation*}
By comparing with the Poisson branching process, one easily sees that
\begin{eqnarray}\label{eq:lower-bound}
\lambda_c(K)\ge 1\ \text{for any symmetric stochastic kernel}\ K.
\end{eqnarray}

\begin{definition}[Two kernel dimensions]\label{def:kernel-dimensions}
An exponent $s>0$ is admissible if there are constants $\delta,b>0$ and a sequence $(K_i)_{i\ge 0}$ of symmetric stochastic kernels on $X$ such that
\begin{enumerate}
\item[] $\forall\,i\ge 0$, $\forall\,x,y\in V(X)$, $d_X(x,y)\ge\delta,\ K_i(x,y)\le b\,d_X(x,y)^{-s},$ and $\lim\limits_{j\rightarrow\infty}\lambda_c(K_j)=1.$
\end{enumerate}
It is strongly admissible if additionally
\begin{equation}\label{eq:diffuse}
 K_i(x,x)=0\ (x\in V(X)),\  \|K_i\|_\infty:=\sup_{x,y\in V_i}K_i(x,y)\rightarrow 0.
\end{equation}
Write $\mathcal{A}(X)$ (resp.\,\,$\mathcal{A}^{+}(X)$) for the set of all admissible (resp.\,\,strongly admissible) exponents $s>0.$ Define the following two percolation dimensions:
$$\pdim_{\mathrm{ker}}(X)=\sup\{\{0\}\cup\mathcal{A}(X)\},\ \pdim_{\mathrm{ker}}^{+}(X)=\sup\left\{\{0\}\cup\mathcal{A}^{+}(X)\right\}.$$
Clearly $\pdim_{\mathrm{ker}}(X)\geq \pdim_{\mathrm{ker}}^{+}(X).$
\end{definition}

\begin{theorem}\label{thm:canopy}
For the canopy tree $\mathcal{T}$, $\pdim_{\mathrm{ker}}(\mathcal{T})=\pdim_{\mathrm{ker}}^{+}(\mathcal{T})=\infty.$
\end{theorem}

Now a fundamental question arises: Is there a natural variant of $\pdim$ such that its value is $1$ for the canopy tree $\mathcal{T}$?
{\it To this end}, we introduce escape percolation dimension. For any $L\ge 1$ and $A\ge 0$, call $\gamma:\ \mathbb{Z}_+\rightarrow X$ an $(L,A)$-quasi-geodesic ray if
$$L^{-1}\vert m-k\vert-A\le d_X(\gamma(m),\gamma(k))\le L\vert m-k\vert+A,\ \forall\,m,k\in\mathbb{Z}_+.$$
Define rough escape vertex set $\mathcal{E}^{\infty}(u,R;L,A,C)$ for any $u\in V(X),R\in (0,\infty)$ and $L\ge 1,A\ge 0, C\ge 0$ as follows: It consists of all vertices $v\in V(X)$ such that
$d_X(v,u)\leq R,$ and there is an $(L,A)$-quasi-geodesic ray $\gamma$ from $u$ with $d_X(v,\gamma)\leq C.$ View
$$N^{\infty}(u,R;L,A,C)=\left\vert\mathcal{E}^{\infty}(u,R;L,A,C) \right\vert$$
as the escape volume. For any $j\in\mathbb{N},$ define dyadic annulus
$$A_j^X(u)=\left\{v\in V(X):\ 2^{j-1}<d_X(v,u)\le 2^j\right\},\ u\in V(X).$$
Given $s>0.$ Say symmetric stochastic kernel sequence $(K_n)_{n\ge 1}$ on $X$ is an escape-controlled exponent-$s$ witness if there are constants $B\in (0,\infty),L\ge 1, A,C,C_0\ge 0$ such that
\begin{eqnarray}
\nonumber && K_n(u,v)\le B\left(1+d_X(u,v)\right)^{-s},\ u,v\in V(X),\ n\in\mathbb{N};\\
\label{eq:escape-mass-control}&&\sum\limits_{v\in A_j^X(u)}K_n(u,v)\le B2^{-js}N^{\infty}\left(u,C_02^j;L,A,C\right),\ u\in V(X),\ j\ge 1,\ n\ge 1;\\
\nonumber &&\mbox{and}\ \lim\limits_{n\to \infty}\lc(K_n)=1.
\end{eqnarray}

\begin{definition}[Escape percolation dimension]\label{def:escape-dimension}
Define escape percolation dimension as
$$\pdim_{\mathrm{esc}}(X)=\sup\left\{\{0\}\cup\{s>0:\ \exists\ \text{an escape-controlled exponent-$s$ witness}\}\right\}.$$
\end{definition}
\smallskip

\begin{theorem}\label{thm:canopy-1}
{\bf (i)} For the canopy tree $\mathcal{T},$ $\pdim_{\mathrm{esc}}(\mathcal{T})=1.$ {\bf (ii)} There is a locally finite connected graph $X$ quasi-isometric to a ray $P$ such that
vertex degrees of $X$ are unbounded,
\[
\pdim_{\mathrm{esc}}(X)=\infty\ \mbox{while}\ \pdim_{\mathrm{esc}}(P)=1.
\]
\end{theorem}

\subsection{Relation to earlier results}
Xiang and Zou~\cite{Xiang2020} proved that every countably infinite group admits a symmetric generating probability measure with finite percolation threshold, which answer affirmatively Georgakopoulos and Haslegrave \cite[Problem 8.2]{Ge-Ha2020}.
Theorem~\ref{thm:envelope} additionally provides thresholds arbitrarily close to one under any prescribed nonsummable symmetric envelope. Either of Theorems~\ref{thm:mixture} and \ref{thm:envelope} gives a negative answer to
Georgakopoulos and Haslegrave \cite[Problem 8.5]{Ge-Ha2020}.

Recall Grimmett and Li \cite{Gr-Li2020} studied connective constants of weighted SAWs on groups. Georgakopoulos \cite{Ge2024} investigated connective dimension $\nudim(G)$ and percolation one $\pdim(G)$ of groups, and proved
that $\nudim(G)\geq\pdim(G)$ for any group $G$, $\pdim(G)=\nudim(G)=d_+(G)$ for any polynomial growth group $G$. Theorem \ref{thm:dimensions} shows $\pdim(G)=\nudim(G)=d_+(G)$ for any group $G$.

There has been a different but related question concerning a prescribed family of spread-out kernels. Penrose~\cite{Pen1993} established branching-process asymptotics for spread-out percolation in Euclidean settings; Bollob\'as, Janson and Riordan~\cite{Bo-Ja2007} obtained another proof using inhomogeneous random graphs. Spanos and Tointon~\cite{Sp-To2025} proved that $p_c(G_R)V_G(R)\to 1$ for range-$R$ graphs $G_R$ of vertex-transitive graphs $G$ of superlinear polynomial growth,
which extends work of \cite{Pen1993, Bo-Ja2007} and shows that
\begin{enumerate}
\item[] any virtually nilpotent group $G$ is strongly percolative, namely $\lim\limits_{n\rightarrow\infty}\lambda_c(\mu_n)=1$ with each $\mu_n$ being the uniform distribution on $B_G(n)$ for any its Cayley graph.
\end{enumerate}
Here $p_c(G_R)$ is the critical probability of Bernoulli bond percolation on $G_R.$ Theorem \ref{thm:mixture} selects a countable mixture whose decay is controlled by the original family, and its proof does not use a spread-out percolation theorem. And the $\lim\limits_{j\rightarrow\infty}\lambda_c(\mu_j)=1$ phenomenon occurs in Theorems \ref{thm:envelope} and \ref{thm:dimensions}. Particularly, Theorem \ref{thm:dimensions} answers positively Problems 5.1, 8.1 and Conjecture 8.3 in Georgakopoulos \cite{Ge2024}.

Finally, we want to know wether there is a natural extension or variant of percolation dimension $\pdim$ for arbitrary graphs such that
\begin{enumerate}
\item[]
it can capture the dead-end phenomena and the large scale geometry of graphs, and is finite for a certain class of groups/graphs with super-polynomial volume growth; and the dimension for canopy trees is one.
\end{enumerate}
Recall Theorems \ref{thm:canopy} and \ref{thm:canopy-1}. We think the $\pdim_{\mathrm{esc}}$ is such a dimension for graphs with {\it bounded degrees}, and the related core problem is as follows.
\begin{problem}
Is $\pdim_{\mathrm{esc}}$ invariant under quasi-isometries between connected infinite graphs of uniformly bounded degrees? Is there a finitely generated group or connected locally finite quasi-transitive graph with supper-polynomial growth and finite escape percolation dimension?
\end{problem}
\vskip 2mm

We prove Theorems \ref{thm:mixture}, \ref{thm:envelope} and \ref{thm:dimensions} respectively in Sections \ref{sec:construction}--\ref{sec:growth}, and Theorems \ref{thm:canopy} and \ref{thm:canopy-1} in Section \ref{sec:modify-dimension}.

\section{\bf Proof of Theorem \ref{thm:mixture}}\label{sec:construction}
Throughout Sections~\ref{sec:construction}--\ref{sec:envelopes}, $G$ is countably infinite. Norms are taken with respect to counting measure. For $A\subseteq G$, write
$xA=\{xa:\, a\in A\}$ and $A^m=\{a_1\cdots a_m:\, a_i\in A\}$ with $A^0=\{e\}$. If $A$ is symmetric and contains $e$, then $A^m$ also contains all such products of fewer than $m$ factors.

\subsection{Summable superposition}
The Poisson model is well defined on a countable product space. Symmetry makes $J\left(x^{-1}y\right)$ independent of the ordering of $\{x,y\}$, and left translation preserves the law. For each $x$,
\[
 \E_J\sum_{y\ne x}N_{\{x,y\}}
 =\sum_{g\ne e}J(g)<\infty.
\]
Consequently the random graph is almost surely locally finite simultaneously at all vertices. Translation invariance and countability also imply
\begin{equation}\label{eq:rootglobal}
 \Prob_J(\text{There is an infinite cluster})=0 \ \Longleftrightarrow\ \Prob_J(|C_J(e)|=\infty)=0.
\end{equation}

If $J\le L$, independent Poisson superposition couples the $J$-graph as a subgraph of the $L$-graph. A countable version is given by the following

\begin{lemma}[Summable superposition]\label{lem:superposition}
Let $(J_i)_{i\ge0}$ be deterministic symmetric nonnegative kernels with $\sum_i\|J_i\|_1<\infty$. Sample the Poisson variables independently over all colors $i$ and all unordered pairs. Their union has law $\Prob_{J_\infty}$ with $J_\infty=\sum_iJ_i$.
If $C_m(e)$ uses only colors $0,\cdots,m$, then
\begin{equation}\label{eq:clusterunion}
 C_{J_\infty}(e)=\bigcup_{m\ge0}C_m(e)\ \text{almost surely}.
\end{equation}
\end{lemma}
\begin{proof}
For each pair $\{x,y\},$ the sum of the means is finite. The increasing sum of its Poisson counts is therefore finite almost surely, and its generating function is
\[
 \exp\left((z-1)\sum_iJ_i\left(x^{-1}y\right)\right),\ 0<z\le1,
\]
by the bounded convergence theorem from the finite sums. It is Poisson with the required mean. Distinct pairs still use disjoint independent coordinate families. Notice
$$\|J_\infty\|_1=\sum_i\|J_i\|_1<\infty.$$

Clearly $\bigcup_{m\ge 0}C_m(e)\subseteq  C_{J_\infty}(e)$ almost surely. Every connection in the union $\bigcup_{m\ge 0}C_m(e)$ is realized by a finite path, and each edge of that path occurs in some finite-index color. Taking the largest of these finitely many indices, we see almost surely $ C_{J_\infty}(e)\subseteq\bigcup_{m\ge 0}C_m(e).$ Thus \eqref{eq:clusterunion} holds.
\end{proof}

\subsection{A finite exploration estimate}
For any $a>0$, let $T_a\in\N\cup\{\infty\}$ be the total progeny of a Galton-Watson process started from one individual with Poisson$(a)$ offspring, and $\rho_a=\Prob(T_a=\infty)$; where Poisson$(a)$ denotes a Poisson random variable with mean $a.$
Then
$$\rho_a>0\ \mbox{for}\ a>1.$$
{\it Indeed}, it is well-known that the extinction probability $\Prob(T_a<\infty)$ is the smallest fixed point of $f(z)=\mathbb{E}\left[z^{\Pois(a)}\right]=\exp\{a(z-1)\}$ in $[0,1]$, obtained by iterating $f$ from zero. Since $f(0)>0$ and
\[
 f(1-h)-(1-h)=(1-a)h+O\left(h^2\right)<0
\]
for sufficiently small $h>0$, we get a fixed point in $(0,1).$

\begin{lemma}[Stopped exploration]\label{lem:exploration}
Let $q\in\Mzero(G)$ have finite support, and $\delta=\|q\|_\infty$. For $a>0$ and $M\in\mathbb{N}$,
\begin{equation}\label{eq:exploration}
 \left|\Prob_{aq}\left(|C(e)|\ge M\right)-\Prob\left(T_a\ge M\right)\right|
 \le\left(aM^2+\frac{a^2M}{2}\right)\delta.
\end{equation}
Consequently, if $a>1$ and $M$ is fixed, then every such $q$ with small enough $\|q\|_\infty$ satisfies
\begin{equation}\label{eq:seed}
 \Prob_{aq}\left(|C(e)|\ge M\right)\ge\frac{3\rho_a}{4}.
\end{equation}
\end{lemma}
\begin{proof}
The assertion is immediate for $M=1$. Fix an enumeration of $G$ to order newly discovered vertices. Let $S$ be the set of all discovered vertices, including the active queue. Initially $S=\{e\}$. When processing an unprocessed vertex $x\in S$, query all pairs $\{x,y\}$ with $y\notin S$ and $q\left(x^{-1}y\right)>0$, add the endpoints with positive Poisson counts $N_{\{x,y\}},$ and then stop if at least $M$ vertices have been discovered or the queue is empty. Thus a whole row $\{\{x,y\}:\, y\notin S\}$ is processed before the size test, and an overshoot is allowed.

At the start of every row before stopping, $|S|<M$. Every queried pair in this row is fresh. {\it In fact}, a previously queried pair has a previously processed endpoint. If it equaled $\{x,y\}$ with $y\notin S$, that processed endpoint would have to be $x$, contrary to its selection. By the independence of unqueried coordinates under adaptive revelation, the current counts are conditionally independent Poisson variables of means $a q\left(x^{-1}y\right)$.

For each direction leading from $x$ into $S$, add a new independent auxiliary Poisson count with the corresponding mean; do not reuse any physical count. The completed row $\{\{x,y\}:\ y\not=x\}$ total has conditional Poisson distribution with mean $a$, independent of the past. Its value differs from the number of distinct new vertices only if an auxiliary count is positive or a physical new-direction count $N_{\{x,y\}}$ ($y\notin S$) is at least two. The conditional probability of the first event is at most $a|S|\delta\le a M\delta$. For the second, $\Prob\left(\Pois(z)\ge 2\right)\le z^2/2$ gives the bound
\[
 \frac{a^2}{2}\sum_gq(g)^2\le\frac{a^2\delta}{2}.
\]
Before the first discrepancy the two queues agree. At most $M$ rows can be processed before extinction or discovery of $M$ vertices.
Summing these conditional error bounds proves~\eqref{eq:exploration}.
%Completed offspring counts have a fixed conditional distribution and hence are independent in their sequential order; after a discrepancy the branching process is continued using independent counts.

Finally, $\Prob(T_a\ge M)\ge\rho_a$, and an error of at most $\rho_a/4$ proves~\eqref{eq:seed}.
\end{proof}

\subsection{Finite dependence and averaging}
Fix a symmetric, finitely supported intensity kernel $J$ with $J(e)=0$ and an $M\in\N$. Write
\begin{equation}\label{eq:localsets}
 H=\{e\}\cup\supp J,\ K=H^{2M},\ Z_y=\one_{\{|C_J(y)|\ge M\}},\ \tau=\E_J Z_e.
\end{equation}

\begin{lemma}[Local threshold events]\label{lem:local}
The variable $Z_y$ is determined by the edge variables with both endpoints in $yH^M$; $Z_y$ and $Z_z$ are independent if $y^{-1}z\notin K.$
\end{lemma}
\begin{proof} Note $C_J(y)$ has at least $M$ vertices if and only if it contains a tree with $M$ vertices including root $y.$ Such a tree can be obtained by successively adjoining an adjacent vertex, and all its vertices lie in $yH^{M-1}$.
Hence $\{|C_J(y)|\ge M\}$ is determined inside the stated finite set. If $yH^M$ and $zH^M$ intersect, then $ya=zb$ for some $a,b\in H^M$, and
\[
 y^{-1}z=ab^{-1}\in H^M(H^M)^{-1}=H^{2M}=K.
\]
This implies that $Z_y$ and $Z_z$ are independent when $y^{-1}z\notin K.$
\end{proof}

\begin{lemma}[Averaging a finite-dependence field]\label{lem:averaging}
For any probability measure $q$ on $G$, not necessarily symmetric, let
\[
 U_q(x)=\sum_gq(g)Z_{xg},\ \delta=\|q\|_\infty.
\]
Then $\E_JU_q(x)=\tau$ and $\Var_J(U_q(x))\le|K|\delta$. Particularly, for any finite $F\subset G$ and $r>0$,
\begin{equation}\label{eq:averaging}
 \Prob_J\Bigl(\exists\, x\in F:\, U_q(x)<\tau-r/4\Bigr)
 \le\frac{16|F||K|\delta}{r^2}.
\end{equation}
\end{lemma}
\begin{proof}
The expectation follows from left-translation invariance. The covariance expansion is absolutely convergent due to $|\Cov(Z_y,Z_z)|\le1$ and $\sum_{g,h}q(g)q(h)=1$. By Lemma~\ref{lem:local},
\begin{align*}
 \Var_J(U_q(x))
 &=\sum_{g,h}q(g)q(h)\Cov_J(Z_{xg},Z_{xh})\\
 &\le\sum_gq(g)\sum_{h:\,g^{-1}h\in K}q(h)
 \le |K|\delta;
\end{align*}
where for fixed $g$, the inner sum has at most $|K|$ terms, each at most $\delta$. Chebyshev's inequality followed by a union bound over $F$ proves~\eqref{eq:averaging}.
\end{proof}

\subsection{One independent layer doubles the threshold}
\begin{lemma}[Cluster merging]\label{lem:merging}
Note \eqref{eq:localsets} and suppose $\tau\ge r>0$. Let $b>0$ and $q\in\Mzero(G)$ with
$$\delta=\|q\|_\infty\le\frac{r}{8M}.$$
Superpose an independent layer of intensity $bq$ on the $J$-model and denote the new cluster rooted at $e$ by $C^+(e)$. Then
\begin{equation}\label{eq:mergingfailure}
 \Prob\Bigl(|C_J(e)|\ge M,\ \left|C^+(e)\right|<2M\Bigr)
 \le\frac{16|K|^2\delta}{r^2}+\exp\{-brM/2\}.
\end{equation}
Consequently,
\begin{equation}\label{eq:merging}
 \Prob_{J+bq}\left(\left|C^{+}(e)\right|\ge 2M\right)
 \ge\tau-\frac{16 |K|^2\delta}{r^2}-\exp\{-brM/2\}.
\end{equation}
\end{lemma}
\begin{proof}
Set $A=C_J(e)$. When $M\le |A|<2M$, connectivity gives $A\subseteq H^{2M}=K$, since any vertex of $A$ can be joined to $e$ by a simple old path of length at most $|A|-1$. Let
\[
 \mathcal G=\{U_q(x)\ge\tau-r/4\text{ for any }x\in K\}.
\]
By Lemma~\ref{lem:averaging}, $\Prob_J\left(\mathcal G^c\right)\le 16|K|^2\delta/r^2$. On $\mathcal G\cap\{M\le|A|<2M\}$, for any $x\in A,$
\begin{align}\label{eq:outgoingmass}
\sum_{y\notin A}q\left(x^{-1}y\right)Z_y
 &=U_q(x)-\sum_{y\in A}q\left(x^{-1}y\right)\nonumber\\
 &\ge \tau-r/4-|A|\delta\ge r/2;
\end{align}
where $Z_y=1$ for $y\in A$. %The simultaneous bound over the deterministic set $K$ is why this estimate applies to the configuration-dependent set $A$.

Condition on the entire old configuration, so that
\[
  \mbox{both $A$ and}\ T=\{y\notin A:\ |C_J(y)|\ge M\}\ \mbox{are fixed},\ \vert A\vert\geq M.
\]
The new layer retains its independent Poisson law. Its total number of edges from $A$ to $T$ is Poisson with mean
\[
 b\sum_{x\in A}\sum_{y\in T}q\left(x^{-1}y\right)
 \ge\frac{br|A|}{2}\ge\frac{brM}{2}.
\]
This sum is finite, being at most $b|A|$.
%, even if $q$ has infinite support.
Each unordered pair occurs exactly once because $A\cap T=\varnothing$. The probability of no such edge is therefore at most $\exp\{-b r M/2\}$. Any such edge joins two distinct old clusters, each of size at least $M$, and hence yields a new cluster of size at least $2M$. Adding the probability of $\mathcal G^c$ proves~\eqref{eq:mergingfailure}. Thus
\begin{eqnarray*}
\Prob_{J+bq}\left(\left|C^{+}(e)\right|\ge 2M\right) &\ge &  \Prob\Bigl(|C_J(e)|\ge M\Bigr)-\Prob\Bigl(|C_J(e)|\ge M,\ \left|C^+(e)\right|<2M\Bigr)\\
&\ge & \tau-\frac{16 |K|^2\delta}{r^2}-\exp\{-brM/2\}.
\end{eqnarray*}
\end{proof}

\begin{proof}[\bf Proof of Theorem~\ref{thm:mixture}]
Fix $t\in (1,\infty)$ and put
\[
a=\frac{1+t}{2},\ B=\frac{t-1}{2},\ \rho=\rho_a>0,\ r=\rho/2,\ u=2^{-1/2}.
\]
For $i\ge0$, prescribe the additional intensities, error bounds, and thresholds by
\begin{equation}\label{eq:budgets}
 b_i=B(1-u)u^i,\ \eta_i=\rho\,2^{-i-4},\ M_i=2^iM_0.
\end{equation}
Then
\begin{equation}\label{eq:budgetidentities}
 \sum_i b_i=B,\ 2\sum_i\eta_i=\rho/4,\
 b_iM_i=B(1-u)M_0\,2^{i/2}.
\end{equation}
Choose an integer $M_0\ge2$ so large that
\[
 \frac{rB(1-u)M_0}{2}
 \ge\sup_{i\ge0}\left\{2^{-i/2}\log(1/\eta_i)\right\}.
\]
The supremum is finite because $\log(1/\eta_i)=\log(16/\rho)+i\log2$. This ensures
\begin{equation}\label{eq:exponentialerror}
 e^{-rb_iM_i/2}\le\eta_i\ (i\ge 0).
\end{equation}
After fixing $M_0$, Lemma~\ref{lem:exploration} allows us to choose $n_0$ with
\begin{equation}\label{eq:initialmass}
 \tau_0=\Prob_{aq_{n_0}}(|C(e)|\ge M_0)\ge 3\rho/4.
\end{equation}

Suppose $n_0<\cdots<n_i$ have been chosen. Define
\[
 J_i=aq_{n_0}+\sum_{k<i}b_kq_{n_{k+1}},\ H_i=\{e\}\cup\supp J_i,\ K_i=H_i^{2M_i}.
\]
The sets $H_i$ and $K_i$ are deterministic and finite. As $\delta_n=\|q_n\|_\infty\to 0$, we can choose $n_{i+1}>n_i$ so that
\begin{equation}\label{eq:indexchoice}
 \delta_{n_{i+1}}\le\frac{r}{8M_i},\
 \frac{16|K_i|^2\delta_{n_{i+1}}}{r^2}\le\eta_i.
\end{equation}
For definiteness, take the least admissible index. No random configuration is used in this choice.

Set $\tau_i=\Prob_{J_i}(|C(e)|\ge M_i)$. Whenever $\tau_i\ge r$, Lemma~\ref{lem:merging}, applied to $J_i$ and $b_iq_{n_{i+1}}$, gives
\[
 \tau_{i+1}\ge\tau_i-2\eta_i
\]
by~\eqref{eq:exponentialerror}--\eqref{eq:indexchoice}. Starting from~\eqref{eq:initialmass}, induction and~\eqref{eq:budgetidentities} yield
\begin{equation}\label{eq:uniformmass}
 \tau_i\ge\frac{3\rho}{4}-2\sum_{k<i}\eta_k
 \ge\rho/2=r\ (i\ge 0).
\end{equation}
In particular, the hypothesis $\tau_i\ge r$ holds at every step.

All the indices are now fixed. Sample the independent colors of intensities $aq_{n_0}$ and $b_iq_{n_{i+1}}$, $i\ge0$, and let
\begin{equation}\label{eq:finalkernel}
 J_\infty=aq_{n_0}+\sum_{i\ge0}b_iq_{n_{i+1}},\
 \mu_t=t^{-1}J_\infty.
\end{equation}
Note $\|J_\infty\|_1=a+B=t$. Then $\mu_t\in\Mzero(G)$ is the required convex combination with weights $a_0=a/t$ and $a_{i+1}=b_i/t$. By Lemma~\ref{lem:superposition}, the union has law $\Prob_{t\mu_t}$ and contains each finite-stage graph; and thus, for its root cluster $C_\infty(e)$,
\[
 \Prob(|C_\infty(e)|\ge M_i)\ge\tau_i\ge r\ (i\ge 0).
\]
The events on the left decrease to $\{|C_\infty(e)|=\infty\}$ because $M_i\to\infty$. Therefore,
\[
 \theta_{\mu_t}(t)\ge r>0.
\]

Finally, a common bound $q_n\le W$ is preserved term by term:
\[
 \mu_t(g)\le t^{-1}\left(a+\sum_i b_i\right)W(g)=W(g).
\]
This bound is independent of $t$.
\end{proof}

\section{\bf Proof of Theorem \ref{thm:envelope}}\label{sec:envelopes}

\begin{proof}[\bf Proof of Theorem~\ref{thm:envelope}]
Suppose first that $\sum_gw(g)=\infty$. Since $w(e)<\infty$, deleting $e$ does not change this. For each $n\ge1$, set
\begin{eqnarray}\label{eq:w-revise}
 v_n(g)=\one_{\{g\ne e\}}\min\{w(g),1/n\}.
\end{eqnarray}
Then $\sum_gv_n(g)=\infty$. {\it Indeed}, if infinitely many nonidentity values of $w$ are at least $1/n$, then their truncated sum diverges. Otherwise, removing these finitely many finite values leaves a divergent sum on which $v_n=w$.

Choose a finite symmetric set $F_n\subseteq G\setminus\{e\}$ such that
\begin{eqnarray}\label{eq:def-q_n}
 A_n=\sum_{g\in F_n}v_n(g)\ge 1,\ q_n(g)=A_n^{-1}v_n(g)\one_{F_n}(g).
\end{eqnarray}
Such a set exists by divergence and symmetrization of a finite partial sum. The measures $q_n$ belong to $\Mzero(G)$, have finite support, and satisfy
\begin{eqnarray}\label{eq:q_n-norm}
 q_n\le w,\ \|q_n\|_\infty\le 1/n.
\end{eqnarray}

By Theorem \ref{thm:mixture} with $t_j=1+1/j$ ($j\in\mathbb{N}$) and \eqref{eq:comparison}, we obtain that
\begin{enumerate}
  \item[]
there is a sequence of countable convex combinations $\mu_{t_j}$ of the $(q_n)_{n\ge 1}$ with percolation thresholds and connective constants tending to $1$; and every common pointwise envelope of the original family is preserved by this same sequence.
\end{enumerate}
Hence both sequence conditions in Theorem \ref{thm:envelope} hold.

Conversely, suppose $\sum_gw(g)<\infty$. Choose a nonempty finite set $F$ with $\sum_{g\notin F}w(g)<1/2$. Every $\mu\in\M(G)$ satisfying $\mu\le w$ has $\mu(F)>1/2$ and hence an atom at least $d=1/(2|F|)$.
For any such $\mu,$ by \eqref{eq:atom},
\[
 \lc(\mu)\ge \left(1-d^2\right)^{-1/2}>1,
 \ \nu(\mu)\le \left(1-d^2\right)^{1/2}<1.
\]
Neither sequence condition can hold. If no probability measure satisfies the bound, those conditions are already false. This proves all the equivalences.
\end{proof}

\section{\bf Proof of Theorem \ref{thm:dimensions}}\label{sec:growth}
In this section $G$ is infinite and finitely generated.

\begin{lemma}\label{lem:growthseries}
The series $\sum_g(1+|g|)^{-s}$ diverges for $0<s<d_+(G)$ and converges for $s>d_+(G)$. For any fixed $c>0$, the series $\sum_g e^{-c|g|^s}$ diverges for $0<s<\alpha_+(G)$ and converges for $s>\alpha_+(G)$.
\end{lemma}
\begin{proof}
If $0<s<d_+=d_+(G)$, choose $s<u<d_+$. Along unbounded radii $R$, the definition of the limsup gives $V_G(R)\ge R^u$. Hence
\[
 \sum_{|g|\le R}(1+|g|)^{-s}\ge V_G(R)(1+R)^{-s}\longrightarrow\infty
\]
along those radii. This also covers $d_+=\infty$. If $s>d_+$, choose $d_+<u<s$. There is $C<\infty$ such that $V_G(R)\le C(1+R)^u$ for all $R$. Summing over dyadic annuli gives
\[
 \sum_g(1+|g|)^{-s}\le C_0+C_1\sum_{k\ge0}2^{-k(s-u)}<\infty\ \mbox{for some constants}\ C_0,C_1>0.
\]

If $0<s<\alpha_+=\alpha_+(G)$, choose $s<u<\alpha_+$. Along unbounded radii, $\log V_G(R)\ge R^u$, and thus, for every $c>0$,
\[
 \sum_{|g|\le R}e^{-c|g|^s}\ge\exp(R^u-cR^s)\longrightarrow\infty.
\]
If $s>\alpha_+$, choose $\alpha_+<u<s$ with $u>0$. The limsup definition gives $V_G(R)\le e^{CR^u}$ after increasing $C$ to cover bounded $R\ge1$. Since word lengths are integers,
\[
 \sum_g e^{-c|g|^s}
 \le1+\sum_{m\ge1}V_G(m)e^{-cm^s}
 \le1+\sum_{m\ge1}e^{Cm^u-cm^s}<\infty.
\]
The last series is eventually bounded by $\sum_m e^{-(c/2)m^s}$, which converges for $s>0$.
\end{proof}

For any two nonnegative functions $f$ and $g$ on $\mathbb{Z}_+,$ write $f\asymp g$ if for two positive constants $c_1$ and $c_2,$
$$c_1g(n)\leq f(n)\le c_2g(n),\ n\in\mathbb{Z}_+.$$

\begin{lemma}\label{lem:endpoints}
{\bf (i)} If $V_G(R)\asymp R^d$ for some $d>0$, then $\polyW_d(G)$ and $\polyW_d^\nu(G)$ hold.
{\bf (ii)} For $0<s\le1$, put
\[
 \beta_s(G)=\limsup_{R\to\infty}\frac{\log V_G(R)}{R^s}.
\]
Then $\expW_s(G)$ holds if and only if $\beta_s(G)>0$. Particularly, if $\alpha_+(G)>0$, its boundary exponent is admissible exactly when $\beta_{\alpha_+(G)}(G)>0$.
\end{lemma}
\begin{proof}
For~\textup{(i)}, write $v_m=V_G(m)-V_G(m-1)$, with $V_G(-1)=0$. Summation by parts yields
\begin{align*}
 \sum_{m=0}^N v_m(1+m)^{-d}
 &=V_G(N)(1+N)^{-d}\\
 &\quad+\sum_{m=0}^{N-1}V_G(m)
          \bigl((1+m)^{-d}-(2+m)^{-d}\bigr).
\end{align*}
For large $m$, the last summand is bounded below by a positive constant times $1/m$, because
\[
 (1+m)^{-d}-(2+m)^{-d}
 =d\int_{m+1}^{m+2}x^{-d-1}\,dx
 \ge d(m+2)^{-d-1}
\]
and $V_G(m)\ge c m^d$. The series therefore diverges, by Theorem \ref{thm:envelope}, (i) holds.

For~\textup{(ii)}, if $\beta_s=\beta_s(G)>0$, choose $0<c<c_0<\beta_s$. Along unbounded radii with $\log V_G(R)\ge c_0R^s$,
\[
 \sum_{|g|\le R}e^{-c|g|^s}\ge e^{(c_0-c)R^s}\longrightarrow\infty.
\]
Conversely, if $\beta_s=0$, then for each $c>0$ one has $V_G(m)\le e^{(c/2)m^s}$ for all sufficiently large integers $m$, and
\[
 \sum_g e^{-c|g|^s}\le C_c+\sum_{m\ge m_c}V_G(m)e^{-cm^s}
 \le C_c+\sum_{m\ge m_c}e^{-(c/2)m^s}<\infty
\]
for some positive constant $C_c.$ Thus, by Theorem \ref{thm:envelope}, (ii) is true.
\end{proof}

\begin{proof}[\bf Proof of Theorem \ref{thm:dimensions}]

Theorem~\ref{thm:envelope} and Lemma \ref{lem:growthseries}, applied to $(1+|g|)^{-s}$ and $e^{-c|g|^s}$, immediately give~\eqref{eq:dimensionformulas}, \eqref{eq:polycriterion} and the first equivalence in~\eqref{eq:expcriterion}.
And the remaining equivalence in~\eqref{eq:expcriterion} is a consequence of Lemma \ref{lem:endpoints}.
\end{proof}

\section{\bf Proofs of Theorems \ref{thm:canopy} and \ref{thm:canopy-1}}\label{sec:modify-dimension}
\begin{proof}[\bf Proof of Theorem \ref{thm:canopy}] {\bf Step 1} (A branching kernel). Let $T$ be a rooted tree in which every generation-$n$ vertex has $b_n$ children with $2\le b_n\in\N$ and $b_n\to\infty\ (n\rightarrow\infty)$. Set
\begin{equation}\label{eq:branch-weights}
a_0=b_0^{-1},\ a_n=\frac{1-a_{n-1}}{b_n}\ (n\ge 1).
\end{equation}
Give each edge between generations $n$ and $n+1$ weight $a_n$, and every other pair weight zero; then the obtained kernel $K$ is a zero-diagonal symmetric stochastic kernel with $0<a_n\le b_n^{-1}$ and $\lc(K)=1$.

{\it In fact}, induction gives $0<a_n\le1/b_n\le1/2$. The root row sum is $b_0a_0=1$, and a generation-$n$ row, $n\ge1$, has sum $a_{n-1}+b_na_n=1$. Fix $\lambda>1$. Exploration away from a vertex is a branching process in a deterministic varying environment, with generation-$n$ offspring distribution being binomial distribution $\operatorname{Bin}\left(b_n,1-e^{-\lambda a_n}\right)$. Its mean, for $n\ge1$, is
\[
 m_n=b_n\left(1-e^{-\lambda a_n}\right)
 =(1-a_{n-1})\frac{1-e^{-\lambda a_n}}{a_n}\longrightarrow\lambda.
\]
Choose $n_0$ and $m>1$ such that $m_n\ge m$ for $n\ge n_0$. Starting from one fixed generation-$n_0$ vertex, let $Z_j$ count its open descendants after $j$ generations, with $Z_0=1$, and set $M_j=\E Z_j$ and $\mu_j=m_{n_0+j}$. The offspring variance $\sigma_j^2$ satisfies $\sigma_j^2\le\mu_j$. Conditional expectation and conditional variance give
\[
 M_{j+1}=\mu_jM_j,\ M_j\ge m^j,\ \Var(Z_{j+1})=\mu_j^2\Var(Z_j)+\sigma_j^2M_j.
\]
Dividing by $M_{j+1}^2$ and summing the resulting recursion yields
\begin{equation}\label{eq:secondmoment}
 \frac{\E Z_k^2}{M_k^2}
 =1+\sum_{j=0}^{k-1}\frac{\sigma_j^2}{\mu_j^2M_j}
 \le1+\sum_{j=0}^{k-1}\frac1{M_{j+1}}
 \le1+\frac1{m-1}.
\end{equation}
Since $\E Z_k=\E[Z_k\one_{\{Z_k>0\}}]$, by Cauchy-Schwarz inequality, $\mathbb{P}(Z_k>0)\ge(m-1)/m$. The events $\{Z_k>0\}$ decrease with $k$, so survival has positive probability. The finite path from the original root to the selected vertex is open with positive probability, independently of its descendant edges. Thus the root percolates for any $\lambda>1$; and $\lc(K)\le 1$. By \eqref{eq:lower-bound}, $\lc(K)=1$.
\smallskip

{\bf Step 2} (Embedding the branching part). Fix an integer $L\ge1$ and take $b_n=2^{L+n}$. Generation $n$ has
\[
N_n=\prod_{j=0}^{n-1}b_j=2^{nL+n(n-1)/2}
\]
vertices, with $N_0=1$. Put $h_n=L+nL+n(n-1)/2$. Then each $h_n$ is strictly increasing and
\[
|F_{h_n}|=2^{L-1}N_n\ge N_n.
\]
Inject generation $n$ into $F_{h_n}$, and let $S_L$ be the union of the images. All vertices of $S_L$ are leaves of $\mathcal{T}$. Transfer the branching kernel to $S_L$, calling it $Q_L$. Relabelling preserves symmetry, row sums on $S_L$, and the critical parameter.

A support edge from generation $n$ to generation $n+1$ has ambient distance $2h_{n+1}$ and weight at most $2^{-(L+n)}$. Since
\begin{equation}\label{eq:embedding-distance}
2h_{n+1}\le4(L+n+2)^2,
\end{equation}
for every $s>0$,
\[
Q_L(u,v)d_{\mathcal{T}}(u,v)^s
\le4^s2^{-(L+n)}(L+n+2)^{2s}
\le c_s,
\]
where $c_s=4^s\sup_{t\ge 1}\left\{2^{-t}(t+2)^{2s}\right\}<\infty$. This constructs a stochastic kernel only on $S_L$. We can complete it on the complement without adding diagonal mass.
\smallskip

{\bf Step 3} (Completing all remaining rows). Set $D=L+2$. Partition $V(\mathcal{T})$ into finite complete binary-tree blocks of depth $D$ as follows. For each integer $k\ge0$ and each vertex $z$ of height
\[
(k+1)(D+1)-1,
\]
take the block consisting of $z$ and its descendants down to height $k(D+1)$. Every vertex belongs to exactly one block: its height lies in exactly one of these disjoint bands, and it has a unique ancestor at the top height of that band. Each block $B$ has $2^{D+1}-1$ vertices and diameter at most $2D$.

Write $R_B=B\setminus S_L$. Only blocks in the bottom height band can meet $S_L$, and in those blocks $S_L$ can remove only height-zero leaves. A block has $2^D$ such leaves, so in every case
\[
|R_B|\ge 2^{D+1}-1-2^D=2^D-1\ge2.
\]
Define on all of $V(\mathcal{T})^2$
\[
K_L(u,v)=
\begin{cases}
Q_L(u,v),&u,v\in S_L,\\
(|R_B|-1)^{-1},&u\ne v,\ u,v\in R_B\text{ for some block }B,\\
0,&\text{otherwise}.
\end{cases}
\]
For $u\in S_L$, the row sum is one by construction of $Q_L$. For $u\in R_B$, exactly $|R_B|-1$ entries equal $(|R_B|-1)^{-1}$, so that row also sums to one. The kernel is symmetric and has zero diagonal. Moreover,
\[
\sup_{u,v\notin S_L}K_L(u,v)\le\frac1{2^D-2}\le2^{-L},
\ \|Q_L\|_\infty\le2^{-L}.
\]

For a complementary-block edge,
\[
K_L(u,v)d_{\mathcal{T}}(u,v)^s
\le\frac{(2D)^s}{2^D-2}
 =\frac{(2L+4)^s}{2^{L+2}-2}.
\]
The supremum of the last expression over $L\ge1$ is finite. Taking $b_s$ to be the maximum of this supremum and $c_s$ proves the required common envelope for every off-diagonal pair.

There are no kernel edges between $S_L$ and its complement. The complement is a union of finite components, whereas the part on $S_L$ has critical parameter one by Step~1. Hence $\lambda_c(K_L)=1$. The branching part has infinitely many support edges, so the support is countably infinite. The sequence $(K_L)_L$ satisfies the strong conditions on the entire graph, proving both dimension assertions.
\end{proof}

\begin{proof}[\bf Proof of Theorem \ref{thm:canopy-1}] {\bf Step 1} (Shared-Poisson coupling). For real random variables $Y,Z$, write $Y\preceq Z$ for stochastic domination if $\mathbb{P}(Y>r)\le \mathbb{P}(Z>r),\ r\in\mathbb{R}$.
Fix $\lambda\ge 0$. For $a\in [0,1]$, let
\[
\eta_a=\operatorname{Bernoulli}\left(1-e^{-\lambda a}\right)+\mathrm{Poisson}(\lambda(1-a))\ \mbox{with independent summands}.
\]
Here $\operatorname{Bernoulli}(p)$ is a random variable with the law $p\delta_1+(1-p)\delta_0$ for any $p\in [0,1].$ Then
$$\eta_b\preceq\eta_a\ \mbox{for any}\ 0\le a\le b\le 1.$$

{\it Indeed}, take independent variables
\[
U\sim \mathrm{Poisson} (\lambda a),\ V\sim\mathrm{Poisson}(\lambda(b-a)),\ W\sim \mathrm{Poisson}(\lambda(1-b)).
\]
Then $\widehat\eta_a=\one_{\{U>0\}}+V+W,\ \widehat\eta_b=\one_{\{U+V>0\}}+W$ have the required marginal laws. Since $\one_{\{U+V>0\}}\le\one_{\{U>0\}}+V,$ we have $\widehat\eta_b\le\widehat\eta_a$ almost surely.
\smallskip

{\bf Step 2} (Uniform atom gap). Let $K$ be a symmetric stochastic kernel on a countable set. Suppose that for every vertex $x$, there is a vertex $g(x)$ with $K(x,g(x))\ge\delta$, where $\delta\in(0,1]$ is independent of $x$. Then there is $\varepsilon(\delta)>0$, independent of $K$, such that
\[
\lambda_c(K)\ge1+\varepsilon(\delta).
\]

{\it Actually}, fix a root and explore its cluster in a deterministic queue order. Let $S$ be the set of discovered vertices. When processing an unprocessed $x\in S$, the pairs $\{x,y\}$ with $y\notin S$ are fresh, exactly as in Lemma~\ref{lem:exploration}. Write $a=K(x,g(x))\ge\delta$.

Complete the current row using fresh independent auxiliary Poisson variables for all directions into $S$, including the diagonal direction; these variables do not create physical edges. Do not reuse a previously revealed count. The special direction $g(x)$ now has a Poisson count of mean $\lambda a$, is physical if its endpoint is new and auxiliary otherwise. The sum of all other completed counts is an independent $\mathrm{Poisson}(\lambda(1-a))$ variable. The number of distinct new vertices is bounded by the indicator that the special count is positive plus this sum, and hence has conditional law stochastically dominated by $\eta_a$. This remains valid when $g(x)=x$, since an auxiliary diagonal count only increases the bound. Infinite rows cause no problem: their total completed Poisson count is finite almost surely, because its mean is $\lambda$.

From Step 1, $\eta_a\preceq\eta_\delta$. Using fresh auxiliary randomness at each step therefore couples the exploration below a Galton--Watson process with offspring law $\eta_\delta$. Its mean is
\[
m_\delta(\lambda)=1-e^{-\lambda\delta}+\lambda(1-\delta).
\]
Set $c_\delta=\delta-1+e^{-\delta}>0$. Then $m_\delta(1)=1-c_\delta$, and
\[
0\le m_\delta'(\lambda)=\delta e^{-\lambda\delta}+1-\delta\le1.
\]
Thus, for $1\le\lambda\le1+c_\delta/2$, $m_\delta(\lambda)\le1-c_\delta/2<1$. The dominating process is subcritical, so the root cluster is almost surely finite. Applying the argument at every vertex and using countability excludes any infinite component. We may take $\varepsilon(\delta)=c_\delta/2$.
\smallskip

{\bf Step 3} (Escape volume on one-ended trees). Let $Y$ be an infinite one-ended tree of maximum degree at most $\Delta<\infty$. For fixed $L\ge1$, $A,C\ge0$, there is a finite $C_{\Delta,L,A,C}$ such that, for every vertex $u$ and every real $R\ge0$,
\[
\lfloor R\rfloor+1
\le N^{\infty}(u,R;L,A,C)
\le C_{\Delta,L,A,C}(1+R).
\]
Here $\lfloor R\rfloor$ is the biggest integer no more than $R.$

{\it In fact}, there is a unique geodesic ray $\gamma_u$ from $u$. It is an $(L,A)$-quasi-geodesic for every $L\ge1$, $A\ge0$, which proves the lower bound.

We give a uniform bound on the distance of any $(L,A)$-quasi-geodesic ray $\gamma$ from $\gamma_u$. Let $D=\lceil L+A\rceil$, so successive values of $\gamma$ have distance at most $D$. Here $\lceil a\rceil$ is the smallest integer no less than $a\in\mathbb{R}.$ Interpolate between these values by tree geodesics. Fix an index $n$ for which $z=\gamma(n)$ is not on $\gamma_u$, and let $p$ be its attachment point to $\gamma_u$. The component of $Y\setminus\{p\}$ containing $z$ is finite: otherwise local finiteness would give a second ray and hence another end. The interpolated path enters this component through $p$ and eventually exits through $p$, since the quasi-geodesic lower bound forces $\gamma(k)$ to leave every finite set.

Choose a last crossing of $p$ before time $n$ and a first crossing after time $n$. There are integer indices $i\le n\le j$ adjacent to those crossings with
\[
d_Y(\gamma(i),p)\le D,\ d_Y(\gamma(j),p)\le D.
\]
The quasi-geodesic lower bound implies $j-i\le L(2D+A)$. The upper bound then gives
\[
d_Y(\gamma(n),p)
\le L(n-i)+A+D
\le L^2(2D+A)+A+D=:H_0.
\]
Thus every point of every such ray is within distance $H_0$ of $\gamma_u$.

Put $H=\lceil H_0+C\rceil$. Every vertex in the escape set is within distance $H$ of $\gamma_u$. Its nearest point on $\gamma_u$ has distance at most $R$ from $u$, since the path from $u$ to that vertex passes through its projection. There are at most $\lfloor R\rfloor+1$ possible projections. A degree bound gives
\[
M_\Delta(H):=\sup_{v\in V(Y)}|B_Y(v,H)|<\infty.
\]
The escape set is therefore covered by at most $\lfloor R\rfloor+1$ such balls, proving the upper bound with $C_{\Delta,L,A,C}=M_\Delta(H)$.
\smallskip

{\bf Step 4} (Escape percolation dimension of $\mathcal{T}$ is $1$). Suppose an escape-controlled exponent-$s$ witness exists for some $s>1$, with constants as in \eqref{eq:escape-mass-control}. By Step 3, for a constant $D_1<\infty$ depending on these fixed parameters,
\[
\sum_{v\in A_j^{\mathcal{T}}(u)}K_n(u,v)
\le B2^{-js}C_{3,L,A,C}(1+C_0 2^j)
\le D_1\,2^{-j(s-1)}.
\]
This is uniform over $n,u$. Choose $J$ large enough that
\[
D_1\sum_{j\ge J}2^{-j(s-1)}<\frac{1}{2},
\]
and set $R=2^{J-1}$. The annuli with $j\ge J$ cover precisely the vertices at distance greater than $R$, so
\[
\sum_{v\in B_{\mathcal{T}}(u,R)}K_n(u,v)>\frac{1}{2}\ (n\ge1,\ u\in V(\mathcal{T})).
\]
The radius depends on $s,B,C_0,L,A,C$, as well as the fixed degree bound. Since
$$M(R)=\sup_u|B_{\mathcal{T}}(u,R)|<\infty,$$
every row has an atom at least $\delta=1/(2M(R))$. By Step 3, $\lambda_c(K_n)\ge1+\varepsilon(\delta)$, contradicting the witness condition. Thus $\pdim_{\mathrm{esc}}(\mathcal{T})\le 1$.

Theorem~\ref{thm:envelope}, applied on $\Z$ to $w(g)=(1+|g|)^{-1}$, gives $B_0>0$ and $\mu_n\in\M_0(\Z)$ satisfying
\[
\mu_n(g)\le B_0(1+|g|)^{-1},\ \lambda_c(\mu_n)\longrightarrow 1.
\]
Equivalently, one can use Lemma~\ref{lem:endpoints}(i). Recall $\Gamma=x_0x_1\cdots$ is the distinguished ray of $\mathcal{T}$. Define a bijection $\ell:\ \Z\to\Gamma$ by
\[
\ell(0)=x_0,\ \ell(z)=x_{2z-1},\ \ell(-z)=x_{2z},\ z\ge 1.
\]
It satisfies $d_{\mathcal{T}}(\ell(a),\ell(b))\le2|a-b|$ for all $a,b\in\Z$. Define the kernels
\[
K_n(u,v)=
\begin{cases}
\mu_n\left(\ell^{-1}(v)-\ell^{-1}(u)\right),&u,v\in\Gamma,\\
1,&u=v\notin\Gamma,\\
0,&\text{otherwise}.
\end{cases}
\]
They are symmetric and every row sums to one. On $\Gamma$ its percolation model is a relabelling of the $\mu_n$-model on $\Z$; vertices outside $\Gamma$ have only diagonal mass and hence are isolated in the open graph. Thus $\lambda_c(K_n)=\lambda_c(\mu_n)\to 1\ (n\rightarrow\infty)$.

For any $u,v\in\Gamma$, by the Lipschitz inequality,
\[
K_n(u,v)\le 2B_0\left(1+d_{\mathcal{T}}(u,v)\right)^{-1}.
\]
Taking $B=\max\{1,2B_0\}$ also covers every other pair, including the diagonal outside $\Gamma$. Choose $L=1$, $A=C=0$, and $C_0=1$. From every vertex of $\mathcal{T},$ there is a geodesic ray, so
\[
N^{\infty}\left(u,2^j;1,0,0\right)\ge 2^j+1.
\]
Since every annular row sum is at most one,
\[
\sum_{v\in A_j^{\mathcal{T}}(u)}K_n(u,v)
\le 1\le B2^{-j} N^{\infty}\left(u,2^j;1,0,0\right).
\]
All requirements in \eqref{eq:escape-mass-control} hold with $s=1$. Hence $\pdim_{\mathrm{esc}}(\mathcal{T})\ge 1$.
\smallskip

{\bf Step 5} (The $\pdim_{\mathrm{esc}}$ is not quasi-isometrically invariant in unbounded degree setting).
Starting with $P=p_0p_1\cdots$, attach $2^h$ new leaves directly to $p_h$ for each $h\ge 0$. Call the resulting graph $X$, and write $F_h^X$ for the attached leaves to $p_h.$ Assign height $h$ to $p_h$ and to every vertex of $F_h^X$. The height map $\pi:\,X\to\mathbb{Z}_+\cong P\ (\mbox{identifying}\ h\ \mbox{with}\ p_h)$ satisfies
\[
|\pi(u)-\pi(v)|\le d_X(u,v)\le|\pi(u)-\pi(v)|+2,
\]
and is onto. It is a quasi-isometry. The graph is locally finite, but its degrees are unbounded.

Take the branching tree of Step~1 of the proof of Theorem~\ref{thm:canopy}, with $b_n=2^{n+1}$. Its generation-$n$ size is
$N_n=2^{n(n+1)/2}$. Set $h_n=n(n+1)/2$ and biject generation $n$ onto $F_{h_n}^X$, whose size is exactly $N_n$. Transfer the branching kernel to the selected leaves, and put diagonal mass one on all unselected vertices, with zero entries between the two parts. This defines a symmetric stochastic kernel $K$ with $\lambda_c(K)=1$.

A branching edge between generations $n$ and $n+1$ has ambient length
$h_{n+1}-h_n+2=n+3$ and weight at most $2^{-n-1}$. For every $s>0$, the constant
\[
c_s=\max\left\{1,\,\sup_{n\ge 0}\left\{2^{-n-1}(n+4)^s\right\}\right\}
\]
is finite and gives $K(u,v)\le c_s\left(1+d_X(u,v)\right)^{-s}$, including all diagonal entries.

To check the escape restriction, let $u$ have height $h$ and let $R\ge1$ be an integer. A ball around $u$ can meet only heights between $\max\{0,h-R\}$ and $h+R$, so
\[
|B_X(u,R)|\le2R+1+\sum_{k=\max\{0,h-R\}}^{h+R}2^k
\le4\cdot2^{h+R}.
\]
The geodesic ray from $u$ towards increasing heights passes through $p_{h+R}$. Every leaf of $F_{h+R}^X$ is within distance one of that ray and at distance at most $R+2\le3R$ from $u$. Thus
\[
N^{\infty}(u,3R;1,0,1)\ge 2^{h+R},\ |B_X(u,R)|\le 4 N^{\infty}(u,3R;1,0,1).
\]
Taking $R=2^j$, the pointwise envelope implies
\[
\begin{split}
\sum_{v\in A_j^X(u)}K(u,v)
\le c_s2^s2^{-js}\left|B_X\left(u,2^j\right)\right| \le 4c_s2^s2^{-js} N^{\infty}\left(u,3\cdot2^j;1,0,1\right).
\end{split}
\]
Choose $B=4c_s2^s$, $L=1$, $A=0$, $C=1$ and $C_0=3$. The constant sequence $K_n=K$ is an exponent-$s$ witness for every $s>0$. Hence $\pdim_{\mathrm{esc}}(X)=\infty$. While $\pdim_{\mathrm{esc}}(P)=1$ can be proved similarly to
Step 4.
\end{proof}

\end{document}